\documentclass[11pt,reqno]{amsart}
\usepackage[a4paper,left=26mm,right=26mm,top=23mm,bottom=23mm]{geometry}
\usepackage{amsmath,amssymb,amsthm,mathtools,mathrsfs}
\usepackage{xcolor}

\usepackage[colorlinks=true,linkcolor=blue!45!black,citecolor=blue!45!black,urlcolor=blue!45!black]{hyperref}
\usepackage{microtype}

\newcommand{\F}{\mathcal F}
\newtheorem{theorem}{Theorem}[section]
\newtheorem{proposition}[theorem]{Proposition}
\newtheorem{conjecture}[theorem]{Conjecture}
\newtheorem{lemma}[theorem]{Lemma}
\newtheorem{corollary}[theorem]{Corollary}
\theoremstyle{definition}
\newtheorem{definition}[theorem]{Definition}

\theoremstyle{remark}
\newtheorem{remark}[theorem]{Remark}
\newcommand{\ind}{\mathbf 1}
\newcommand{\AI}{\mathcal A}
\newcommand{\rk}{r}

\newcommand{\D}{\Delta}
\newcommand{\bd}{\partial}

\newcommand{\pre}{\preccurlyeq}

\title[The Kropholler conjecture]{Boundary rank, gate projections and the Kropholler conjecture}
\author{Nansen Petrosyan}
\address{School of Mathematical Sciences, University of Southampton, Southampton SO17 1BJ, UK}
\begin{document}

\begin{abstract}
We prove the Kropholler conjecture on splittings of finitely
generated groups over codimension-one subgroups.  We assign a rank to the boundary of an almost
invariant set and count the cosets of maximal height in its boundary.
Minimising these two quantities allows us to choose a relatively finite
corner whenever two translates have noncommensurable stabilisers.
Avoiding these corners gives a second wallspace whose dual cube
complex has compact hyperplanes. The nested cuts theorem of Dicks and Dunwoody then gives
a tree realising the splitting.
\end{abstract}

\maketitle

\section{Introduction}
The decomposition of groups into simpler groups is a central problem in geometric group theory. A fundamental result of Stallings \cite{stallings,stallings71} asserts that a finitely generated group $G$ admits a nontrivial splitting over a finite subgroup if and only if the number of ends of $G$ is greater than one. The study of relative ends, introduced by Houghton \cite{houghton} and developed by Scott \cite{scott}, raises the question of how far Stallings' theorem extends to splittings over infinite subgroups. This question is closely related to algebraic analogues of decomposition theorems for 3-manifolds and to splittings of Poincar\'e duality groups.

Let $H$ be a subgroup of $G$. Recall that a subset of $G$ is {\it $H$-finite} if it is contained in a finite union of right cosets of $H$. A subset $A$ is {\it $H$-proper} if neither it nor its complement is $H$-finite, and is {\it $H$-almost invariant} if $A\triangle Ag$ is $H$-finite for every $g\in G$. In 1988 Kropholler proposed the following generalisation of Stallings' theorem (see \cite{dunwoody17,niblosageev}).

\begin{conjecture}[Kropholler]\label{kropholler}
Let $G$ be a finitely generated group and $H\leq G$. Suppose that there exists an $H$-proper $H$-almost invariant subset $A$ of $G$ such that $AH=A$. Then $G$ splits nontrivially over a subgroup commensurable with a subgroup of $H$.
\end{conjecture}

A geometric interpretation of relative ends is provided by Sageev's construction \cite{sageev95}. An $H$-proper $H$-almost invariant set satisfying $HA=A$ yields an essential action of $G$ on a CAT(0) cube complex with one orbit of hyperplanes. Such an action need not give a splitting. For instance, some Coxeter groups with property (FA) admit essential cubical actions. The additional right invariance in Conjecture \ref{kropholler} is therefore of particular importance. In their study of relative ends and duality groups, Kropholler and Roller \cite{KR} considered the following bi-invariant formulation.

\begin{conjecture}[Kropholler--Roller]\label{kr}
Let $G$ be a finitely generated group and $H\leq G$. Suppose that there exists an $H$-proper $H$-almost invariant subset $A$ of $G$ satisfying $HAH=A$. Then $G$ splits nontrivially over a subgroup commensurable with a subgroup of $H$.
\end{conjecture}

For the splitting conclusion these two conjectures are equivalent. Indeed, by a reduction of Dunwoody and Roller \cite{DR} (see also \cite[Lemma 2.6]{petrosyan}), the hypotheses of Conjecture \ref{kropholler} give a subgroup $L\leq H$ and an $L$-proper $L$-almost invariant set $B$ with $LBH=B$. Since $L\le H$, this identity implies $LBL=B$. Thus it suffices to prove Conjecture \ref{kr}.

Several important cases have been established. The work of Kropholler and Roller on splittings when $G$ and $H$ are Poincar\'e duality groups \cite{KR,KRPD} was motivated by the algebraic torus theorem. Dunwoody and Roller \cite{DR} obtained the splitting assertion for $H$ virtually polycyclic and for $H$ finitely generated and commensurated in $G$. Using the geometry of the dual cube complex, Sageev \cite{sageev97} proved Conjecture \ref{kr} for quasiconvex subgroups of hyperbolic groups. Further cubical approaches include the study of the singularity obstruction by Niblo \cite{niblo} and the panel collapse construction of Hagen and Touikan \cite{HT}, which gives a proof under an additional hypothesis. In \cite{petrosyan}, we introduced the notion of finite splitting height and proved the conjecture for subgroups satisfying that condition. This includes subgroups of finite height, and in particular strongly quasiconvex subgroups, as well as relatively quasiconvex subgroups of relatively hyperbolic groups with virtually polycyclic peripheral subgroups. 

Dunwoody gave two approaches to the general conjecture, whose difficulties are discussed in the revised version of \cite{dunwoody23}.  The purpose of the present paper is to obtain a finite descent without imposing a height condition on the subgroup.

\begin{theorem}[Main theorem]\label{main}
Let $G$ be a finitely generated group and let $H\leq G$. Suppose that $G$ contains an $H$-proper $H$-almost invariant subset $A$ such that $HAH=A$. Then $G$ admits a nontrivial splitting over a subgroup commensurable
with a finite intersection of conjugates of $H$. Moreover, $H$ fixes a vertex of the corresponding Bass--Serre tree.
\end{theorem}

In particular, Theorem \ref{main} establishes Conjecture \ref{kr} and, by the reduction above, Conjecture \ref{kropholler}. 
In fact, the splitting in Conjecture \ref{kropholler} can also be chosen so that the original subgroup $H$ fixes a vertex. We explain in Corollary \ref{ordinary} how the right $H$-invariance in the Dunwoody--Roller reduction persists throughout the construction. 

\smallskip
\noindent\emph{Outline of the proof.}
The difficulty with repeating the corner argument of Kropholler
\cite[Lemma 4.17]{kropholler} is that the successive intersections
of conjugates of $H$ need not stabilise. In Section~\ref{sec:rank},
we instead keep track of the cosets occurring in the boundaries
of Boolean combinations of left translates of $A$. Right
$H$-invariance ensures that only finitely many subgroup types
are needed to describe all these boundaries. Ordering these
types by virtual inclusion leads to the notion of
\emph{boundary rank}.

There are two cases to consider. When the stabilisers of two
translates are incomparable under virtual inclusion, passing to a
suitable proper corner decreases the boundary rank. When one is
strictly virtually contained in the other, the rank may stay the
same. In this case we consider two adjacent corners. If both are
proper and have the original rank, they divide the cosets of
maximal height between them. This leads to a second quantity,
which we call the \emph{capacity}. Minimising the boundary rank
and then the capacity gives the required finite descent.

In Section~\ref{sec:orient} we form Sageev's dual cube complex $X$
for the translates of $B$. We show that there are only finitely
many orbits of pairs of transverse hyperplanes. For each such
pair with noncommensurable stabilisers, the argument of
Section~\ref{sec:rank} singles out a corner to be avoided.
We use gate projections  to
find a nonempty $G$-invariant set of vertices outside all these
corners. On restricting the halfspaces to this set, each of the
resulting walls crosses only finitely many others.

In Section~\ref{sec:tree} we apply the dual cube complex construction again,
this time to the restricted walls. The resulting cube complex
has compact hyperplanes, so each halfspace has finite edge
boundary. We use the theorem of Dicks and Dunwoody \cite{DD}
to express a halfspace in terms of nested cuts. A single orbit
of these cuts gives the desired tree.

\subsection*{Formal verification.} 
We provide two formalisations of the main theorem and
its corollary in Lean~4 \cite{lean}. The first follows
the argument of Section~4 more closely and verifies
the results assuming the Dicks--Dunwoody theorem.
The second gives a complete formal verification by
replacing the Dicks--Dunwoody theorem with a nesting
result proved within the formalisation.

\subsection*{AI disclosure}
The starting point of this work was the author's attempt to remove
the finite splitting height hypothesis from his earlier work on the
Kropholler conjecture \cite{petrosyan} by investigating whether
geometric boundedness, rather than finiteness, of edge cuts in
suitable coset graphs could be exploited to obtain a splitting.
In the course of this work, the author engaged in mathematical
discussions with ChatGPT-6.2 and -6.3, which assisted with the
discovery of mathematical ideas, the development of proofs,
the identification and correction of errors, the refinement of
certain arguments, and the initial preparation of the manuscript.
The Lean formalisations were generated using ChatGPT.

The author has made every effort to present the proof
clearly and to give due credit to the origins of the
ideas involved. The author takes full responsibility
for the mathematical content of the paper.

\subsection*{Acknowledgements}
I would like to thank Martin Dunwoody, Peter Kropholler,
Alexander Margolis, Armando Martino and Graham Niblo for many enlightening
discussions over the years. I am especially grateful to
Martin Dunwoody and Peter Kropholler for their support
and encouragement ever since I first learned of the
conjecture.

\section{Boundary rank, capacity and corners}\label{sec:rank}
\subsection{Notation and preliminaries}

Let $G$ be a finitely generated group and fix a finite symmetric
generating set $S$ of $G$. For a subgroup $P\leq G$, a subset $E$
of $G$ is \emph{$P$-finite} if it is contained in a finite union
of right cosets of $P$. A subset $B$ of $G$ is \emph{$P$-proper}
if neither $B$ nor its complement $B^*=G\smallsetminus B$ is
$P$-finite. It is \emph{$P$-almost invariant} if $B\triangle Bg$
is $P$-finite for every $g\in G$.

For any $B\subseteq G$ and $t\in G$, put
\[
 \D_t B=B\triangle Bt^{-1}.
\]
Thus $x\in\D_t B$ precisely when exactly one of $x$ and $xt$
belongs to $B$. Since the Cayley graph $\operatorname{Cay}(G,S)$
is connected, for every $\varnothing\subsetneq B\subsetneq G$
there exists $s\in S$ such that $\D_sB\ne\varnothing$.

For any $u,v\in G$, we have
\[
 \D_{uv}B\subseteq\D_uB\cup(\D_vB)u^{-1}.
\]
Since $P$-finiteness is preserved under right translation and
finite unions, $B$ is $P$-almost invariant if and only if
$\D_sB$ is $P$-finite for every $s\in S$.

If $PB=B$, then each $\D_t B$ is left $P$-invariant and hence
is a union of right $P$-cosets.

We use the convention that the symmetric difference of an
empty family is the empty set.

\begin{definition}[Virtual inclusion]
For subgroups $P,Q\leq G$, write $P\pre Q$ and say that $P$ is \emph{virtually contained} in $Q$ if $[P:P\cap Q]<\infty$, and write $P\sim Q$ if $P\pre Q$ and $Q\pre P$.  Write $P\prec Q$ if $P\pre Q$ but $Q\not\pre P$.
\end{definition}
Virtual inclusion is transitive and induces a partial order on commensurability classes of subgroups of $G$. 

We shall use the following form of B.~H.~Neumann's
coset-covering lemma \cite[(4.2)]{neumann}.

\begin{lemma}[Coset covering lemma]\label{cosetcover}
Let $K,L_1,\ldots,L_n$ be subgroups of $G$ and
suppose that
\[
 xK\subseteq\bigcup_{i=1}^n x_iL_i
\]
for some $x,x_1,\ldots,x_n\in G$. Then $K\pre L_i$
for some $i$ such that $xK\cap x_iL_i\ne\varnothing$.
\end{lemma}

From now on, let $H\leq G$ and let $A$ be an $H$-proper $H$-almost invariant subset satisfying $HAH=A$, as in Theorem \ref{main}. Let $\AI$ be {\it the Boolean algebra} of subsets of $G$ generated by the left translates $gA$, where $g\in G$, with symmetric difference as addition and intersection as multiplication. In other words, $\AI$ is the smallest collection of subsets of $G$ containing all the left translates of $A$ and closed under finite unions, finite intersections and taking complements in $G$. 

Every $B\in\AI$ satisfies $BH=B$, and $\AI$ is invariant under the natural left $G$-action. We call a pair $(P,B)$ \emph{admissible} if $P\leq H$, $B\in\AI$, $PB=B$, and $B$ is a $P$-proper $P$-almost invariant subset. The pair $(H,A)$ is admissible by hypothesis. Thus, for every admissible pair, the two exact invariance conditions $PB=B$ and $BH=B$ hold, in addition to $P$-almost invariance.

\subsection{Boundary types and finite descent}
For subsets $X,Y$ of a set $\Omega$, write
$X^*=\Omega\smallsetminus X$. The four sets
\[
 X\cap Y,\qquad X\cap Y^*,\qquad
 X^*\cap Y,\qquad X^*\cap Y^*
\]
are called the \emph{corners} of $X$ and $Y$.
We say that $X$ and $Y$ \emph{cross} if all four corners
are nonempty, and are \emph{nested} otherwise.

For a subset $C$ of the vertex set of a graph $\Gamma$,
its \emph{edge boundary}, denoted by $\bd C$, consists of
the edges with exactly one endpoint in $C$.
Observe that, for any $X,Y\subseteq V\Gamma$,
\[
 \bd(X^*)=\bd X,\qquad
 \bd(X\cap Y)\subseteq\bd X\cup\bd Y.
\]
In particular, for any corner $C$ of $X$ and $Y$, we have  $\bd C\subseteq\bd X\cup\bd Y$.

We regard each $B\in\AI$ as a subset of the vertex set of
the Cayley graph $\Gamma=\operatorname{Cay}(G,S)$. Then
\[
 \bd B=\{[x,xs]:s\in S,\ x\in\D_s B\}.
\]
Observe that every boundary edge of $B$ already lies in the boundary of one of the translates of $A$ used to form $B$. The subtlety is that, when we pass from $B$ to a corner, only part of an orbit of boundary edges of $B$ may remain in the boundary of the corner. Right $H$-invariance allows us to describe these pieces using a fixed finite collection of coset types, even though the subgroup $P$ preserving $B$ may change during the descent. We first establish this algebraic fact.

 \begin{lemma}[Uniform coset algebra]\label{cosetalgebra}
There is a finite collection $\mathscr K$ of subgroups of $G$,
each a finite intersection of conjugates of $H$, such that
$\mathscr K$ is closed under nonempty finite intersections and
for every $B\in\AI$ and $s\in S$, the set $\D_sB$ is a finite symmetric difference of left cosets of members of $\mathscr K$.
\end{lemma}

\begin{proof}
In this proof it is convenient to pass to functions. For $X\subseteq G$ let $\ind_X:G\to\mathbb F_2$ be its indicator function. The map $X\mapsto\ind_X$ identifies the Boolean ring of subsets of $G$ with the ring $\mathbb F_2^G$ of all functions $G\to\mathbb F_2$ under pointwise operations. Explicitly, for any $X,Y\subseteq G$,
\begin{equation}\label{eq:indicator-identities}
\begin{aligned}
\ind_{X^*}&=1+\ind_X,\\
\ind_{X\cap Y}&=\ind_X\ind_Y,\\
\ind_{X\cup Y}&=\ind_X+\ind_Y+\ind_X\ind_Y,\\
\ind_{X\triangle Y}&=\ind_X+\ind_Y.
\end{aligned}
\end{equation}
Also, $\ind_{\D_tX}(x)=\ind_X(x)+\ind_X(xt)$ for $t\in G$.

Note that the assertion of the lemma is equivalent to showing that  $\ind_{\D_sB}$ is a finite sum of indicators of left cosets of members of $\mathscr K$.

Since $HA=A$ and $A$ is $H$-almost invariant, $\D_t A$ is a finite union of right $H$-cosets for every $t\in G$. For each $t\in G$, fix a finite set $E_t\subseteq G$ containing one representative of each right $H$-coset in $\D_t A$, so that $\D_t A=\bigcup_{f\in E_t}Hf$. Put $E=\bigcup_{s\in S}E_s$.

Suppose $B$ is a Boolean combination of $t_1A,\ldots,t_mA$. Then
\begin{equation}\label{eq:delta-union}
 \D_sB\subseteq\bigcup_{i=1}^m t_i\D_sA
 =\bigcup_{i=1}^m\bigcup_{f\in E_s}t_iHf.
\end{equation}
Fix $i\in\{1,\ldots,m\}$ and $f\in E_s$, and write $u=t_i$. The directed $s$-edges with initial vertices in $uHf$ are precisely the edges $[uhf,uhfs]$ with $h\in H$. To determine which of these belong to the boundary of $B$, we consider $\D_sB\cap uHf$.

Let $x\in uHf$ and write $x=uhf$ with $h\in H$. For each $1\leq j\leq m$, right $H$-invariance gives
\[
\ind_{t_jA}(uh)=\ind_{t_jA}(u).
\]
Put $c_j=\ind_{t_jA}(u)\in\mathbb F_2$. Since $x=(uh)f$, the value of $\ind_{t_jA}(x)$ differs from $c_j$ exactly when $t_j^{-1}uh\in\D_fA$, or equivalently when
\[
x\in t_j(\D_fA)f=\bigcup_{q\in E_f}t_jHqf.
\]
Likewise, since $xs=(uh)fs$, the value of $\ind_{t_jA}(xs)$ differs from $c_j$ exactly when
\[
x\in t_j(\D_{fs}A)f=\bigcup_{q\in E_{fs}}t_jHqf.
\]
Thus, since the cosets in each of the above unions are pairwise disjoint, for $x\in uHf$ we have
\[
\begin{aligned}
\ind_{t_jA}(x)
&=c_j+\sum_{q\in E_f}\ind_{t_jHqf}(x),\\
\ind_{t_jA}(xs)
&=c_j+\sum_{q\in E_{fs}}\ind_{t_jHqf}(x).
\end{aligned}
\]

Since $B$ is a Boolean combination of the $t_jA$, it follows from \eqref{eq:indicator-identities} that its indicator is a polynomial over $\mathbb F_2$ in their indicators. Moreover,
\[
\ind_{\D_sB}(x)
=\ind_B(x)+\ind_B(xs).
\]
It follows that, on $uHf$, the function $\ind_{\D_sB}$ is a polynomial over $\mathbb F_2$ in the coset indicators
\[
\ind_{t_jHqf},\qquad 1\leq j\leq m,\quad q\in E_f\cup E_{fs}.
\]

Multiplying this polynomial by $\ind_{uHf}$ gives $\ind_{\D_sB\cap uHf}$ on all of $G$.
Since a product of indicators is the indicator of the corresponding intersection, expanding the resulting polynomial expresses $\ind_{\D_sB\cap uHf}$ as a finite sum of indicators of finite intersections of left cosets of the form
\[
uHf=(uf)(f^{-1}Hf),\qquad
t_jHqf=(t_jqf)(f^{-1}q^{-1}Hqf).
\]

Let $\mathscr K$ be the collection of all nonempty finite intersections of members of the finite family
\[
\{f^{-1}Hf\mid f\in E\}
\cup
\{f^{-1}q^{-1}Hqf\mid f\in E,\ s\in S,\ q\in E_f\cup E_{fs}\}.
\]
Since every nonempty intersection of left cosets is a left
coset of the intersection of their defining subgroups,
$\ind_{\D_sB\cap uHf}$ is a finite sum  of indicators of left cosets of members of
$\mathscr K$.

Finally, by \eqref{eq:delta-union},
\[
\D_sB=\bigcup_{i=1}^m\bigcup_{f\in E_s}(\D_sB\cap t_iHf).
\]
The assertion now follows by the identity for unions in \eqref{eq:indicator-identities} and the closure of $\mathscr K$ under nonempty finite intersections.
\end{proof}

Let $\mathscr T=\{[K]\mid K\in\mathscr K\}$ be the finite set
of commensurability classes represented in $\mathscr K$, partially
ordered by virtual inclusion, i.e.
\[
 [K]\leq [L]\quad\Longleftrightarrow\quad K\pre L.
\]
For each $\alpha\in\mathscr T$, let $K_\alpha$ be the intersection
of all members of $\mathscr K$ in that class. It has finite index
in each of them and belongs to the same class. Each left coset
of a member of that class is therefore a finite disjoint union,
hence a symmetric difference, of left cosets of $K_\alpha$.

Consequently, if $F\subseteq G$ is a finite symmetric difference
of left cosets of members of $\mathscr K$, then, by cancelling
repeated cosets in pairs, we obtain an expression for $F$ as a
finite symmetric difference of distinct left cosets $xK_\alpha$.
We call these cosets, and their classes, the cosets and classes
\emph{occurring} in $F$. The following lemma shows that this
terminology is well defined.

\begin{lemma}[Uniqueness and stabilisers]\label{uniqueness}
Let $F\subseteq G$ be as above. Then the expression for $F$
as a finite symmetric difference of distinct left cosets
$xK_\alpha$ is unique up to order. Moreover, for any subgroup
$P\leq G$, the following hold.
\begin{enumerate}
\item If $PF=F$, then $P$ permutes the cosets occurring in $F$.
In particular, $P\pre xK_\alpha x^{-1}$ for every coset
$xK_\alpha$ occurring in $F$.
\item If, in addition, $F$ is $P$-finite and $\alpha$ is maximal
among the classes occurring in $F$, then
$xK_\alpha x^{-1}\sim P$ for every coset $xK_\alpha$ of
class $\alpha$ occurring in $F$.
\end{enumerate}
\end{lemma}

\begin{proof}
Existence follows from the preceding paragraph. For uniqueness,
suppose that $F$ admits two distinct decompositions of the stated
form. Taking their symmetric difference and cancelling common
cosets, we obtain
\[
 x_1K_{\alpha_1}\triangle\cdots\triangle x_nK_{\alpha_n}
 =\varnothing,
\]
where $n\geq 1$ and the cosets are pairwise distinct.

After reordering, we may assume that $\alpha_1$ is maximal among
$\alpha_1,\ldots,\alpha_n$. For each $i>1$, if
$\alpha_i=\alpha_1$, then $x_iK_{\alpha_i}$ and
$x_1K_{\alpha_1}$ are disjoint, since they are distinct left
cosets of the same subgroup. Otherwise, maximality of $\alpha_1$
implies that $K_{\alpha_1}\not\pre K_{\alpha_i}$.
By Lemma \ref{cosetcover}, some point of $x_1K_{\alpha_1}$
lies in none of the remaining cosets. This point belongs to
the symmetric difference, a contradiction.
 Hence the two decompositions agree up
to order.

For (1), if $PF=F$ then for each $p\in P$ the translates $pxK_\alpha$ of the cosets occurring in $F$ give a second decomposition of $F$. By uniqueness, $P$ permutes the finitely many cosets occurring in $F$. The stabiliser of $xK_\alpha$ in $P$ is $P\cap xK_\alpha x^{-1}$, and it has finite index in $P$. Hence $P\pre xK_\alpha x^{-1}$.

For (2), suppose that $F$ is $P$-finite and that $\alpha$ is
maximal among the classes occurring in $F$. Fix a coset
$xK_\alpha$ occurring in $F$ and write
\[
 F=xK_\alpha\triangle x_2K_{\alpha_2}
 \triangle\cdots\triangle x_nK_{\alpha_n}.
\]
By $P$-finiteness, there exist $z_1,\ldots,z_r\in G$ such that $F\subseteq\bigcup_{j=1}^r Pz_j.$
Consequently,
\[
\begin{aligned}
 xK_\alpha
 &=F\triangle x_2K_{\alpha_2}\triangle\cdots
 \triangle x_nK_{\alpha_n}\\
 &\subseteq\bigcup_{j=1}^r Pz_j
 \cup\bigcup_{i=2}^n x_iK_{\alpha_i}.
\end{aligned}
\]
Apply Lemma \ref{cosetcover} to this covering, writing
$Pz_j=z_j(z_j^{-1}Pz_j)$. If $K_\alpha\pre K_{\alpha_i}$
for some $i\geq2$, then maximality of $\alpha$ implies that
$\alpha=\alpha_i$, in which case $xK_\alpha$ and
$x_iK_{\alpha_i}$ are disjoint. Thus the coset supplied by
Lemma \ref{cosetcover} must be one of the $Pz_j$.
In particular, there exists $j$ such that
\[
 xK_\alpha\cap Pz_j\ne\varnothing
 \quad\text{and}\quad
 K_\alpha\pre z_j^{-1}Pz_j.
\]
Choose $y\in xK_\alpha\cap Pz_j$. Conjugating the latter
relation by $y$, we obtain
\[
 xK_\alpha x^{-1}
 =yK_\alpha y^{-1}
 \pre yz_j^{-1}Pz_jy^{-1}
 =P.
\]
Together with (1), this gives $xK_\alpha x^{-1}\sim P$.
\end{proof}

\begin{definition}[Boundary rank]\label{rankdef}
For $\alpha\in\mathscr T$, let $h(\alpha)$ be the maximum length (number of strict inequalities) of a chain in $\mathscr T$ ending at $\alpha$. For $B\in\AI$ with $\varnothing\ne B\ne G$, define its
\emph{boundary rank} by
\[
 \rk(B)=\max\{h(\alpha):\alpha\text{ occurs in }\D_sB\text{ for some }s\in S\}.
\]
The maximum exists by connectedness of the Cayley graph  and finiteness of $\mathscr T$.\end{definition}

We also need to know how often the maximum in
Definition~\ref{rankdef} is attained. We count a coset separately
for each generator for which it occurs.

\begin{definition}[Boundary capacity]\label{cap}
For $D\in\AI$ and $j\geq0$, put
\[
 \mathscr B_j(D)=\{(s,xK_\alpha):s\in S,\ h(\alpha)=j,\
                 xK_\alpha\text{ occurs in }\D_sD\}.
\]
For $\varnothing\ne D\ne G$, define the \emph{boundary capacity}
of $D$ to be $\lambda(D)=|\mathscr B_{\rk(D)}(D)|$.
\end{definition}

\noindent Both rank and capacity are invariant under taking complements and
 left translation.
 \begin{remark}
When $H$ is trivial, every coset occurring in a
boundary decomposition is a singleton of height
zero. Thus
\[
 \rk(B)=0,\qquad
 \lambda(B)=\sum_{s\in S}|\D_sB|=2|\bd B|,
\]
where the factor of two accounts for the two
orientations of each boundary edge. In this case,
boundary capacity coincides, up to a factor of two,
with the usual capacity of a cut with unit edge
capacities.
\end{remark}

We record a useful way of reading these expressions. 
\begin{lemma}[Coset detection]\label{detection}
Let $D_1,\ldots,D_m\in\AI$ have boundary rank at most $j$,
and let $\alpha\in\mathscr T$ satisfy $h(\alpha)=j$.
For every $s\in S$ and $x\in G$, there exists a point
$u\in xK_\alpha$ such that, for every $1\leq i\leq m$,
\begin{equation}\label{test}
 u\in\D_sD_i\quad\Longleftrightarrow\quad
 (s,xK_\alpha)\in\mathscr B_j(D_i).
\end{equation}
\end{lemma}
\begin{proof}
Let $\mathscr C$ be the collection of all cosets occurring
in at least one of the symmetric difference decompositions
of $\D_sD_1,\ldots,\D_sD_m$, excluding $xK_\alpha$ if it
occurs. Suppose that
\[
 xK_\alpha\subseteq\bigcup_{C\in\mathscr C}C.
\]
By Lemma~\ref{cosetcover}, there exists $yK_\beta\in\mathscr C$
such that
\[
 K_\alpha\pre K_\beta
 \quad\text{and}\quad
 xK_\alpha\cap yK_\beta\ne\varnothing.
\]
The height bound implies $\alpha=\beta$. But then $xK_\alpha$ and
$yK_\beta$ are distinct left cosets of the same subgroup
and are therefore disjoint, a contradiction.

Thus there exists a point
\[
 u\in xK_\alpha\smallsetminus\bigcup_{C\in\mathscr C}C.
\]
For each $i$, the point $u$ belongs to exactly one coset
in the symmetric difference decomposition of $\D_sD_i$
if $xK_\alpha$ occurs in that decomposition, and to none
otherwise. Consequently,
\[
 u\in\D_sD_i\quad\Longleftrightarrow\quad
 (s,xK_\alpha)\in\mathscr B_j(D_i)
\]
for all $1\leq i\leq m$, as required.
\end{proof}

\subsection{The corner argument}
Fix an admissible pair $(P,B)$ for which $(\rk(B),\lambda(B))$
is least in lexicographic order. Such a pair exists since $(H,A)$
is admissible and both quantities are nonnegative integers.

\begin{lemma}[Boundary rank of corners]\label{support}
Let $X,Y\in\AI$ be nonempty proper subsets of $G$ and put
$r=\max\{\rk(X),\rk(Y)\}$. If $C$ is a nonempty proper
corner of $X$ and $Y$, then
\[
 \rk(C)\leq r,\qquad
 \mathscr B_r(C)\subseteq\mathscr B_r(X)\cup\mathscr B_r(Y).
\]
\end{lemma}
\begin{proof}For every $s\in S$, we have
\[
 \D_sC\subseteq\D_sX\cup\D_sY.
\]
Suppose that $\rk(C)>r$ and choose
$(s,xK_\alpha)\in\mathscr B_{\rk(C)}(C)$.
Since $\rk(X),\rk(Y)<\rk(C)$, we have
\[
 \mathscr B_{\rk(C)}(X)=\mathscr B_{\rk(C)}(Y)
 =\varnothing.
\]
Applying Lemma~\ref{detection} to $C,X,Y$ at height
$\rk(C)$ therefore gives a point $u\in\D_sC$ belonging
to neither $\D_sX$ nor $\D_sY$, contradicting the
above inclusion.
Thus $\rk(C)\leq r$.

Now let $(s,xK_\alpha)\in\mathscr B_r(C)$.
Applying Lemma~\ref{detection} again, this time at
height $r$, gives a point $u\in\D_sC$. Since
$u\in\D_sX\cup\D_sY$, the same lemma implies that
\[
 (s,xK_\alpha)\in\mathscr B_r(X)\cup\mathscr B_r(Y),
\]
as required.
\end{proof}
The next lemma explains why we minimise the boundary
capacity as well as the boundary rank. In its second
part, we specify only one of the two sides defining
the desired corner. This will be important in
Section~\ref{sec:orient}.

\begin{lemma}[Relatively finite corners]\label{corner} Consider the  admissible pair $(P,B)$ above
and put $r=\rk(B)$.
For $g\in G$, put $Q=gPg^{-1}$ and $L=P\cap Q$.
Suppose that $P\not\pre Q$ and let $E$ be the member
of $\{gB,gB^*\}$ which does not contain $1$.
\begin{enumerate}
\item If $Q\not\pre P$ and $D$ is the member of
$\{B,B^*\}$ which does not contain $g$, then $D\cap E$
is $L$-finite.
\item If $Q\pre P$, then at least one of $B\cap E$ and
$B^*\cap E$ is $L$-finite.
\end{enumerate}
\end{lemma}
\begin{proof}
We first recall the calculation in Kropholler's corner argument
\cite[Lemma 4.17]{kropholler}. For either choice of $D$, put $C=D\cap E$.
For each $s\in S$ we have
\begin{equation}\label{parts}
 \D_s C=(\D_sD\cap E)\triangle(\D_sE\cap Ds^{-1}).
\end{equation}
The first term, $\D_sD\cap E$, is $P$-finite. To see that it is also $Q$-finite,
observe that $P\cap E=\varnothing$, since $E$ is right $P$-invariant and $1\notin E$.
Thus for every $f\in G$ we have
\[
 Pf\cap E\subseteq Ef\triangle E.
\]
Since $Ef\triangle E$ is $Q$-finite and $\D_sD$ is a finite disjoint union of $P$-cosets, the first term is $Q$-finite and therefore $L$-finite.

The second term, $\D_sE\cap Ds^{-1}$, is $Q$-finite.
In case (1), since $D$ is right $P$-invariant and
$g\notin D$, we have $gP\cap D=\varnothing$ and hence
\[
 gPf\cap Ds^{-1}\subseteq Df\triangle Ds^{-1}
 =(\D_{fs}D)f.
\]
Since the latter is $P$-finite and $\D_sE$ is a finite
disjoint union of right $Q$-cosets of the form $gPf$,
the second term is also $P$-finite and hence $L$-finite.
In case (2), since $Q\pre P$, we have $[Q:L]<\infty$.
Hence the second term, being $Q$-finite, is also
$L$-finite for either choice of $D$.
Thus $C$ is $L$-almost invariant in both cases.

Suppose now that $C$ is not $L$-finite. Its complement contains
$E^*$, which is not  $Q$-finite. Hence $(L,C)$ is admissible. Applying Lemma \ref{support} and using the minimality, it follows that $\rk(C)=r$.
For each $(s,xK_\alpha)\in\mathscr B_r(C)$,
Lemma~\ref{uniqueness}(2) gives
\[
 xK_\alpha x^{-1}\sim L.
\]

The coset $xK_\alpha$ cannot occur in the decomposition
of $\D_sB$, since otherwise Lemma~\ref{uniqueness}(1)
would give
\[
 P\pre xK_\alpha x^{-1}\sim L\leq Q,
\]
contrary to our hypothesis that $P\not\pre Q$.
Thus $\mathscr B_r(C)\cap\mathscr B_r(B)=\varnothing$.
By  Lemma~\ref{support}, 
we conclude that
\begin{equation}\label{remaining}
 \mathscr B_r(C)\subseteq\mathscr B_r(E).
\end{equation}
In (1) the same reasoning excludes $\D_sE$, since $Q\not\pre P$.
This
gives
\[
 \mathscr B_r(C)\cap\mathscr B_r(E)=\varnothing.
\]
Together with \eqref{remaining}, this implies that
$\mathscr B_r(C)=\varnothing$, contradicting
$\rk(C)=r$. Hence $C$ is $L$-finite, proving (1).

For (2), suppose that neither $C_1=B\cap E$ nor
$C_2=B^*\cap E$ is $L$-finite. Applying
\eqref{remaining} to each of these corners gives
\[
 \mathscr B_r(C_1),\,\mathscr B_r(C_2)
 \subseteq\mathscr B_r(E).
\]
We claim that
\[
 \mathscr B_r(C_1)\cap\mathscr B_r(C_2)=\varnothing.
\]
Otherwise, choose
$(s,xK_\alpha)\in\mathscr B_r(C_1)\cap\mathscr B_r(C_2)\subseteq \mathscr B_r(E)$. Applying Lemma~\ref{detection}
to $C_1,C_2$ and $E$ gives
\[
 \D_sC_1\cap\D_sC_2\cap\D_sE\ne\varnothing, 
\]
which is impossible, since $E=C_1\sqcup C_2$. This proves the claim.

Since $(L,C_1)$ and $(L,C_2)$ are admissible and
$\rk(C_1)=\rk(C_2)=\rk(B)$, minimality gives
$\lambda(C_i)\geq\lambda(B)$ for $i=1,2$.
On the other hand, $\mathscr B_r(C_1)$ and
$\mathscr B_r(C_2)$ are disjoint subsets of
$\mathscr B_r(E)$. Taking cardinalities, we obtain
\[
 2\lambda(B)\leq\lambda(C_1)+\lambda(C_2)
 \leq\lambda(E)=\lambda(B),
\]
which contradicts $\lambda(B)\geq 1$.
This proves (2).
\end{proof}
\section{The dual cube complex and forbidden corners}\label{sec:orient}

We work first with an arbitrary admissible pair $(P,B)$.
We shall need minimality only when we choose the corners to avoid.

We use Sageev's construction to encode the crossing
relations between translates of $B$ in a CAT(0) cube complex.
Although the argument can be formulated entirely in terms
of walls and orientations, we prefer the cubical approach
as it makes the geometry of the construction more transparent.
We briefly recall Sageev's construction and the properties
that we shall need \cite{sageev95,sageevsurvey}.

\subsection{The dual cube complex and finite-orbit subcomplexes}
\label{sec:dual}

Let $W=\{B,B^*\}$. Each translate
\[
 gW=\{gB,gB^*\}
\]
is a partition of $G$, which we call a \emph{wall}.
The two members of this partition are called its
\emph{halfspaces}. Let $\mathcal W$ denote the collection
of all such walls. Throughout, halfspaces are ordered
by inclusion as subsets of $G$. Two walls are said to
\emph{cross} if all four corners determined by their
halfspaces are nonempty.

A wall \emph{separates} two elements of $G$ if they
belong to distinct halfspaces of the wall. Only finitely
many walls separate any two elements of $G$. Indeed,
by translation it suffices to consider $1$ and $t$.
The wall $gW$ separates them precisely when
$g^{-1}\in\D_tB$. This gives only finitely many
possibilities for $gW$, since $\D_tB$ is $P$-finite
and $P$ preserves $W$.

A \emph{consistent orientation} of $\mathcal W$ is a choice
of one side of each wall such that any two chosen sides
intersect. For each $x\in G$, the \emph{principal orientation}
$v(x)$ is defined by choosing the side of each wall
containing $x$.

Consider the graph whose vertices are the consistent
orientations of $\mathcal W$, with two vertices joined by
an edge whenever they differ on exactly one wall. Since
any two elements of $G$ are separated by only finitely
many walls, their principal orientations differ on only
finitely many walls and hence belong to the same connected
component \cite[Lemma~4.3]{nica}.
Restricting to this component, we attach an $n$-cube
along every subgraph isomorphic to the $1$-skeleton of
an $n$-cube, for each $n\geq 2$. By Sageev's theorem
\cite{sageev95,sageevsurvey}, the resulting complex $X$
is a CAT(0) cube complex, called the \emph{dual cube complex}
associated to $\mathcal W$.

The action of $G$ on halfspaces by left multiplication
induces an action on orientations given by
\[
 gV=\{gD\mid D\in V\}.
\]
This action preserves adjacency and sends principal
orientations to principal orientations, since
$gv(x)=v(gx)$. It therefore extends to an action on $X$
by cubical automorphisms. Writing $o=v(1)$, we obtain a
$G$-equivariant map
\[
 v\colon G\longrightarrow X^{(0)},\qquad
 x\longmapsto v(x)=xo.
\]
Thus the principal orientations form the orbit $Go$.
Since $BH=B$, every side of every wall is right
$H$-invariant. Hence $v(xh)=v(x)$ for all $x\in G$
and $h\in H$. In particular, $H$ fixes $o$.

We equip $X^{(0)}$ with the combinatorial metric $d_X$,
that is, the path metric on the $1$-skeleton of $X$.

Recall that the edges of a CAT(0) cube complex are
partitioned into equivalence classes under the equivalence
relation generated by identifying opposite edges of a square.
Each equivalence class determines a \emph{hyperplane},
defined as the union of the midcubes dual to the edges
in that class. These edges are said to be \emph{dual}
to the hyperplane. In particular, every edge is dual to a unique hyperplane. Two distinct hyperplanes are said
to be \emph{transverse} if they intersect.

We collect some standard properties of Sageev's construction
\cite{sageev95,sageevsurvey}. Let $W=\{ B, B^*\}$ and  $J$ denote the hyperplane
corresponding to $W$. Put $Q=G_J$, the setwise stabiliser of $J$.

\begin{theorem}[Properties of the dual cube complex]
\label{dual}
The following hold.
\begin{enumerate}
\item There is a $G$-equivariant bijection between the walls
in $\mathcal W$ and the hyperplanes of $X$. An edge is dual
to a hyperplane precisely when its endpoints differ on the
corresponding wall.
\item Two hyperplanes are transverse if and only if the
corresponding walls cross.
\item For any $x,y\in X^{(0)}$, the distance $d_X(x,y)$
is the number of hyperplanes separating $x$ and $y$.
\item Every hyperplane is a translate of $J$ and $P\leq Q$
with $[Q:P]<\infty$.
\item Every vertex orbit is unbounded.
\end{enumerate}
\end{theorem}

The first three properties hold for any wallspace
consisting of nontrivial walls in which only finitely
many walls separate each pair of points
(see \cite[Section~4]{nica}). We shall use them again in
Section~\ref{sec:tree}. Property (4) is due to Sageev
\cite{sageev95} (see also \cite[Theorem~2.1]{petrosyan}).

\begin{proof}[Proof of (5)]
Since $B$ is $P$-proper, Sageev's construction
\cite{sageev95} gives an action of $G$ on $X$ without
a global fixed point. If $Go$ were bounded, Gerasimov's
fixed-point theorem (see \cite[Corollary~7.G.4]{cornulier})
would imply that $G$ preserves a cube and hence fixes
its centre, a contradiction.
\end{proof}

\begin{remark}\label{halfspaces}
Under the correspondence in Theorem~\ref{dual}(1),
each halfspace $D\subseteq G$ determines a halfspace
\[
 \widehat D=\{V\in X^{(0)}\mid D\in V\}
\]
of $X$. Although $v$ need not be injective, the definition
of the principal orientation gives
\[
 v(a)\in\widehat D\quad\Longleftrightarrow\quad a\in D.
\]
From now on, we shall use
the same notation for these two halfspaces.
\end{remark}

Let $Z$ be any CAT(0) cube complex. The interval $[x,y]$
consists of the vertices on combinatorial geodesics from
$x$ to $y$. It is finite, since only the hyperplanes
separating $x$ and $y$ can distinguish its vertices. A subset $F\subseteq Z^{(0)}$ is \emph{convex} if
$[x,y]\subseteq F$ for all $x,y\in F$. We identify
a convex subset of $Z^{(0)}$ with the full subcomplex
it spans. Throughout, convexity is understood in this
combinatorial sense.

The median $m(x,y,z)$ is the unique vertex in
$[x,y]\cap[y,z]\cap[z,x]$. It chooses the halfspace
containing at least two of the three vertices at each
hyperplane \cite{roller,chepoi}. Indeed, for each hyperplane $J$, let $D$ be the halfspace
determined by $J$ containing at least two of $x,y,z$,
say $x$ and $y$. By convexity of halfspaces,
\[
 m(x,y,z)\in[x,y]\subseteq D.
\]

Every nonempty convex subcomplex $F$ of $Z$ admits a
\emph{gate projection}
\[
 p_F\colon Z^{(0)}\longrightarrow F^{(0)}.
\]
The \emph{gate} $p_F(x)$ of $x$ in $F$ is the unique
vertex of $F$ closest to $x$ in the combinatorial metric.
Moreover, the hyperplanes separating $x$ from $p_F(x)$
are precisely those separating $x$ from $F$.
Indeed, choose $y\in F^{(0)}$ minimising $d(x,y)$.
For every $u\in F^{(0)}$, convexity implies that
$m(x,y,u)\in F\cap[x,y]$, so minimality gives
$m(x,y,u)=y$. Thus $y\in[x,u]$ for every $u\in F^{(0)}$,
which proves uniqueness and the assertion about
separating hyperplanes.

For a cubical action of $G$ on $Z$ and  any subgroup $Q\leq G$, put
\[
 \F_Q(Z)=\{x\in Z^{(0)}:|Qx|<\infty\}.
\]
These are the vertices fixed by some finite-index subgroup of $Q$.

Recall, the \emph{carrier} of a hyperplane $J$ is the union of
all closed cubes intersecting $J$. It is a convex
subcomplex, and each of its vertices is incident to
a unique edge dual to $J$.

\begin{lemma}[Finite-orbit geometry]\label{finitegeometry}
Suppose $\F_Q(Z)$ is nonempty. Then it is convex and the following hold.
\begin{enumerate}
\item If $R\pre Q$, then $\F_Q(Z)\subseteq\F_R(Z)$.
\item A hyperplane $J$ crosses $\F_Q(Z)$ if and only if $Q\pre G_J$.
\item If $y$ is the gate of $x$ in $\F_Q(Z)$, then for every
finite set $\mathscr L$ of hyperplanes there exists $q\in Q$
such that no member of $\mathscr L$ separates $qx$ from $y$.
\end{enumerate}
\end{lemma}
\begin{proof}
Let $u,v\in\F_Q(Z)$. Since both vertices have finite
$Q$-orbits, a finite-index subgroup of $Q$ fixes both
$u$ and $v$ and hence preserves the interval $[u,v]$.
 Thus $\F_Q(Z)$ is convex.

For (1), suppose that $R\pre Q$ and let $x\in\F_Q(Z)$.
Since $(R\cap Q)x\subseteq Qx$ is finite and $R\cap Q$
has finite index in $R$, the orbit $Rx$ is finite.
Hence $\F_Q(Z)\subseteq\F_R(Z)$.

For (2), suppose that $J$ crosses $\F_Q(Z)$. Then
$\F_Q(Z)$ contains an edge $e$ dual to $J$. Both
endpoints of $e$ have finite $Q$-orbits, so $e$ has
finite $Q$-orbit. Since $qe$ is dual to $qJ$ for every
$q\in Q$, the hyperplane $J$ also has finite $Q$-orbit.
Thus $[Q:Q\cap G_J]<\infty$, that is, $Q\pre G_J$.

Conversely, suppose that $Q\pre G_J$ and choose a
vertex $u\in\F_Q(Z)$. Since both $u$ and $J$ have
finite $Q$-orbits, a finite-index subgroup $Q_0$ of $Q$
fixes $u$ and stabilises $J$. In particular, $Q_0$
preserves the carrier of $J$. As the carrier is convex,
the gate of $u$ in the carrier is fixed by $Q_0$, by
uniqueness of the gate. There is a unique edge dual to
$J$ incident to this gate, so $Q_0$ fixes both endpoints
of this edge. Hence both endpoints belong to $\F_Q(Z)$,
and consequently $J$ crosses $\F_Q(Z)$.

For (3), let $Q_0$ be the stabiliser of $y$ in $Q$.
Since $y\in\F_Q(Z)$, the subgroup $Q_0$ has finite
index in $Q$. Let $\mathscr M$ be the finite set of
hyperplanes separating $x$ from $y$. By the defining
property of gate projections, every member of
$\mathscr M$ separates $x$ from $\F_Q(Z)$ and hence
does not cross $\F_Q(Z)$. By (2), each member of
$\mathscr M$ has infinite $Q$-orbit and therefore
infinite $Q_0$-orbit.

For each $M\in\mathscr M$ and $K\in\mathscr L$, the set
\[
 \{q\in Q_0\mid qM=K\}
\]
is either empty or a left coset of the stabiliser of
$M$ in $Q_0$, which has infinite index in $Q_0$.
Since $\mathscr M$ and $\mathscr L$ are finite, we
obtain only finitely many cosets of infinite-index
subgroups of $Q_0$. By Lemma~\ref{cosetcover}, their
union cannot cover $Q_0$. Thus there exists $q\in Q_0$
such that $qM\ne K$ for all $M\in\mathscr M$ and
$K\in\mathscr L$, or equivalently,
\[
 q\mathscr M\cap\mathscr L=\varnothing.
\]
Since $qy=y$, the set $q\mathscr M$ consists precisely
of the hyperplanes separating $qx$ from $y$.
This proves (3).
\end{proof}

Returning to $X$ and $Q=G_J$, we have $o\in\F_Q(X)$ since
$P$ fixes $o$ and has finite index in $Q$. In particular,
$\F_Q(X)=\F_P(X)$ by (1).

\subsection{Transverse hyperplanes}
To count transverse translates of $J$, we work
with the corresponding sides in $G$. In the proof of
\cite[Proposition~7]{niblo}, Niblo obtains the double coset
bound using finite generation of the subgroup. Here we use
right $P$-invariance of $B$.

\begin{lemma}\label{double}
For any admissible pair $(P,B)$ there is a finite set $F\subseteq G$
such that, for every $g\in G$, if $J$ and $gJ$ are transverse, then $g\in PFP$.
Consequently,
\begin{enumerate}
\item there are finitely many $G$-orbits of ordered pairs of
transverse hyperplanes,
\item For every hyperplane $K$ of $X$, there are only
finitely many hyperplanes $L$ transverse to $K$ such
that $G_K\sim G_L$.
\end{enumerate}
\end{lemma}
\begin{proof}
For each $t\in G$, write
\[
 \D_tB=\bigcup_{f\in F_t}Pf
\]
for some finite set $F_t\subseteq G$.

Suppose that $J$ and $gJ$ are transverse. By
Theorem~\ref{dual}(2), the walls $W$ and $gW$ cross.
Let $D$ be the side of $W$ not containing $g$ and
$E$ the side of $gW$ not containing $1$.
Since $D\cap E$ is nonempty and proper, there exist
$x\in D\cap E$ and $s\in S$ such that
$xs\notin D\cap E$.

Suppose first that $xs\notin D$. Then
$x\in\D_sD=\D_sB$, so $x=pf$ for some $p\in P$
and $f\in F_s$. Since $E$ is right $P$-invariant
and $1\notin E$, we have $p\notin E$. As $pf\in E$,
it follows that
\[
 p\in\D_fE=g\D_fB.
\]
Hence $p\in gPq$ for some $q\in F_f$, giving
$g\in Pq^{-1}P$.

If $xs\notin E$, translating by $g^{-1}$ and
interchanging the two walls gives the same conclusion
for $g^{-1}$. Since $S$ is finite and each $F_s$ is finite, there are
only finitely many possibilities for $f$. As each $F_f$
is also finite, there are only finitely many possibilities
for $q$. This proves the first assertion.

For (1), by transitivity we may assume that the first
hyperplane is $J$. Since $P$ fixes $J$, every pair
$(J,pfqJ)$ with $p,q\in P$ is a translate of $(J,fJ)$.
Thus there are only finitely many orbits.

For (2), by transitivity it suffices to consider $J$.
Since $P$ fixes $J$, we have
\[
 \{gJ\mid g\in PfP\}=P(fJ).
\]
Thus the hyperplanes transverse to $J$ form finitely
many $P$-orbits. Let $K$ be any such hyperplane with
$G_K\sim G_J$. Since $P$ has finite index in $G_J$,
we have $P\sim G_K$ and hence
\[
 |PK|=[P:P\cap G_K]<\infty.
\]
Thus every such $K$ has finite $P$-orbit. Since there
are only finitely many $P$-orbits of hyperplanes
transverse to $J$, there are only finitely many such $K$,
proving (2).
\end{proof}

\begin{remark}
Lemma~\ref{double}(2) also gives an affirmative answer
to Question~4.3 of \cite{petrosyan}.
\end{remark}

\subsection{Forbidden corners}
We now return to the minimal admissible pair $(P,B)$
of Section~\ref{sec:rank} and the corresponding hyperplane
$J$ of $X$. By Lemma~\ref{double}(2), each hyperplane
is transverse to only finitely many hyperplanes whose
stabilisers are commensurable with its own. Our aim is
to eliminate the remaining crossings by avoiding a
suitable collection of corners.

\begin{lemma}\label{choice}
Suppose that $J$ and $gJ$ are transverse and that
$P\not\pre gPg^{-1}$. Then there exist halfspaces
$D$ of $W$ and $E$ of $gW$ such that
\begin{enumerate}
\item $D\cap E$ is $(P\cap gPg^{-1})$-finite,
\item $\F_P(X)\subseteq E^*$.
\end{enumerate}
\end{lemma}

\begin{proof}
By Lemma~\ref{corner}, we can choose halfspaces $D$
of $W$ and $E$ of $gW$ such that $D\cap E$ is
$(P\cap gPg^{-1})$-finite and $1\notin E$.
This proves (1).

Since  $P\not\pre G_{gJ}$, by
Lemma~\ref{finitegeometry}(2), $gJ$ does not cross
$\F_P(X)$. Moreover, since $1\notin E$,
Remark~\ref{halfspaces} gives $o=v(1)\in E^*$.
As $o\in\F_P(X)$ and $\F_P(X)$ is convex, it follows
that $\F_P(X)\subseteq E^*$, proving (2).
\end{proof}

By Lemma~\ref{double}(1), there are only finitely many
$G$-orbits of unordered pairs of transverse hyperplanes
with noncommensurable stabilisers. For each such orbit,
choose a representative $(J,gJ)$ as above and a corner
$D\cap E$ satisfying Lemma~\ref{choice}.

\begin{definition}[Forbidden corners]
We call all $G$-translates of the chosen corners
\emph{forbidden corners}. For each $x\in X^{(0)}$,
let $N(x)$ denote the number of distinct forbidden
corners containing $x$, allowing the value $\infty$.
\end{definition}

By construction, the collection of forbidden corners
is $G$-invariant and hence so is the function $N$.

\begin{lemma}\label{through}
The principal vertex $o$ lies in only finitely many forbidden corners.
\end{lemma}
\begin{proof}
By Lemma~\ref{double}(1) it suffices to consider the translates
of one chosen corner. Put $L=P\cap gPg^{-1}$ and write
$D\cap E\subseteq\bigcup_{i=1}^n Lf_i$. If $o$ lies in
$tD\cap tE$, then $t^{-1}\in D\cap E$.
Hence $t^{-1}\in Lf_i$ for some $i$. Since $L$ preserves both
sides, $(tD,tE)=(f_i^{-1}D,f_i^{-1}E)$.
\end{proof}

\subsection{Eliminating forbidden corners}
We use gate projections to remove forbidden corners without
introducing any increase in their number.

\begin{proposition}\label{avoid}
The $G$-invariant set $U=\{x\in X^{(0)}:N(x)=0\}$ is nonempty.
Moreover, $H$ has a finite orbit in $U$.
\end{proposition}

\begin{proof}
Choose $x\in X^{(0)}$ with minimal $N(x)$.
By Lemma~\ref{through}, $N(x)$ is finite.
Suppose that $R\leq G$ and $F=\F_R(X)$ is nonempty.
Put $y=p_F(x)$. We first show that $N(y)\leq N(x)$.

Let $D_1\cap E_1,\ldots,D_n\cap E_n$ be any
distinct forbidden corners containing $y$.
Applying Lemma~\ref{finitegeometry}(3) to the
hyperplanes corresponding to the halfspaces
$D_1,E_1,\ldots,D_n,E_n$, we obtain $a\in R$
such that none of these hyperplanes separates
$ax$ from $y$. Hence
\[
 ax\in D_i\cap E_i\qquad\text{for all }1\leq i\leq n.
\]
Thus $n\leq N(ax)=N(x)$. Since the collection was
arbitrary, it follows that $N(y)\leq N(x)$.
In particular, $N(y)$ is finite.

Suppose now that $N(x)>0$. Then $x$ belongs to
a translate $tD\cap tE$ of one of the forbidden
corners $D\cap E$ chosen above.
Since $N$ is $G$-invariant, replacing $x$ by
$t^{-1}x$ preserves minimality. We may therefore
assume that $x\in D\cap E$.

Take $F=\F_P(X)$ and $y=p_F(x)$. Since $N(y)$
is finite, the preceding argument gives $a\in P$
such that $ax$ belongs to every forbidden corner
containing $y$.

Moreover, $ax\in aD\cap aE$, which is itself a
forbidden corner. By Lemma~\ref{choice}(2), we have
$F\subseteq E^*$. Since $F$ is $P$-invariant,
we also have $F=aF\subseteq aE^*$. Thus
$y\notin aD\cap aE$. It follows that $ax$ belongs
to at least one more forbidden corner than $y$,
giving
\[
 N(y)+1\leq N(ax)=N(x),
\]
contrary to the minimality of $N(x)$. Hence $x\in U$.

Finally, since $H$ fixes $o$, the subcomplex
$F=\F_H(X)$ is nonempty. Applying the first part
of the proof gives
\[
 N(p_F(x))\leq N(x)=0.
\]
Thus $p_F(x)\in U$ and, by definition of $\F_H(X)$,
it has finite $H$-orbit in $U$.
\end{proof}
\section{From restricted walls to a tree}\label{sec:tree}

We now restrict the walls of $X$ to the set $U$ constructed
in Proposition~\ref{avoid}. The resulting dual cube complex
has compact hyperplanes. As in the proof of
\cite[Lemma~4.1]{petrosyan}, we use the resulting finite
edge cuts. To keep track of the finite $H$-orbit, we
construct the map to the tree explicitly.

\subsection{Restricting halfspaces}

We shall apply Sageev's dual cube complex construction,
in the general wallspace formulation of Nica \cite{nica},
to the set $U$ of vertices outside all forbidden corners.
Distinct hyperplanes of $X$ may induce the same partition
of $U$, so we first account for these identifications.

For each hyperplane $K$ of $X$ with halfspaces $D,D^*$,
put
\[
 D_U=U\cap D,\qquad D^*_U=U\cap D^*.
\]
Both sets are nonempty. Indeed, suppose that
$U\subseteq D$, say. By transitivity, every hyperplane
of $X$ is of the form $gK$ for some $g\in G$.
Since $U$ is $G$-invariant, we have
\[
 U=gU\subseteq gD.
\]
Thus no hyperplane separates two vertices of $U$.
By Theorem~\ref{dual}(3), $U$ consists of a single
vertex, necessarily fixed by $G$, contrary to
Theorem~\ref{dual}(5).

We call the partition $\{D_U,D^*_U\}$ of $U$ the
\emph{restricted wall} induced by $K$. Let $\mathcal V$
denote the collection of all distinct restricted walls
on $U$. The restriction map
\[
 \rho\colon\{\text{hyperplanes of }X\}\longrightarrow
 \mathcal V,\qquad K\longmapsto\{D_U,D^*_U\},
\]
is $G$-equivariant, since $U$ is $G$-invariant.

Any two distinct vertices of $U$ are separated by a
finite, nonzero number of restricted walls, since the
same is true of the hyperplanes of $X$.

\begin{lemma}\label{few}
The following hold.
\begin{enumerate}
\item There exists a positive integer $q$ such that
every restricted wall is induced by exactly $q$
hyperplanes of $X$.
\item For every hyperplane $K$ of $X$, the stabiliser
$G_K$ has finite index in $G_{\rho(K)}$.
\item Each restricted wall crosses only finitely many
restricted walls.
\end{enumerate}
\end{lemma}

\begin{proof}
For (1), let $V\in\mathcal V$ and choose $x,y\in U$
on opposite sides of $V$. Every hyperplane of $X$
inducing $V$ separates $x$ and $y$. Hence
$\rho^{-1}(V)$ is finite. Since $G$ acts transitively
on the hyperplanes of $X$ and $\rho$ is $G$-equivariant,
all fibres of $\rho$ have the same cardinality.
Denote this common cardinality by $q$.

For (2), equivariance of $\rho$ gives
$G_K\leq G_{\rho(K)}$. Moreover, $G_{\rho(K)}$
permutes the finite set of hyperplanes inducing
$\rho(K)$. Thus $K$ has finite $G_{\rho(K)}$-orbit,
giving
\[
 [G_{\rho(K)}:G_K]<\infty.
\]

For (3), fix a hyperplane $K$ of $X$ and suppose
that a restricted wall $V$ crosses $\rho(K)$.
Let $K'$ be any hyperplane of $X$ inducing $V$.
Since the restricted walls cross, all four corners
determined by $K$ and $K'$ meet $U$. In particular,
$K$ and $K'$ are transverse.

If $G_K\not\sim G_{K'}$, then by construction
one of these four corners is forbidden and hence
disjoint from $U$, a contradiction. Thus
$G_K\sim G_{K'}$. By Lemma~\ref{double}(2),
there are only finitely many such hyperplanes $K'$.
Since each induces a single restricted wall, only
finitely many restricted walls cross $\rho(K)$.
\end{proof}

\subsection{The second cube complex}

As in Section~\ref{sec:dual}, let $Y$ be the CAT(0)
cube complex dual to $(U,\mathcal V)$ obtained from
the connected component containing the principal
orientations. The map $\iota\colon U\to Y^{(0)}$
sending each vertex to its principal orientation
is $G$-equivariant and injective, since the restricted
walls separate distinct vertices of $U$.

\begin{proposition}[Properties of the second cube complex]
\label{graph}
The following hold.
\begin{enumerate}
\item Every $G$-orbit of vertices of $Y$ is unbounded.
\item $H$ has a finite orbit in $Y^{(0)}$.
\item The hyperplanes of $Y$ form a single $G$-orbit.
\item Every hyperplane of $Y$ is compact.
\item The action of $G$ on $Y$ is cocompact.
\item Every hyperplane stabiliser in $Y$ is
commensurable with a conjugate of $P$.
\end{enumerate}
\end{proposition}

\begin{proof}
For (1), by Lemma~\ref{few}(1), each restricted wall
is induced by exactly $q$ hyperplanes of $X$.
Thus counting separating hyperplanes gives
\[
 d_X(x,y)=q\,d_Y(\iota(x),\iota(y))
 \qquad(x,y\in U),
\]
where $d_Y$ is the combinatorial metric.
Since every vertex orbit in $X$ is unbounded by
Theorem~\ref{dual}(5), equivariance of $\iota$
gives an unbounded vertex orbit in $Y$.
Hence every vertex orbit is unbounded, since
the action is by isometries.

Assertion (2) follows from Proposition~\ref{avoid}
and equivariance of $\iota$.

For (3), since the hyperplanes of $X$ form a single
$G$-orbit and $\rho$ is $G$-equivariant and surjective,
the restricted walls form a single $G$-orbit.
The assertion follows from the equivariant
correspondence between restricted walls and
hyperplanes of $Y$.

For (4), let $M$ be a hyperplane of $Y$.
By Lemma~\ref{few}(3), $M$ is transverse to only
finitely many other hyperplanes. The hyperplanes
of $M$, viewed as a CAT(0) cube complex in its own
right, are precisely the intersections $M\cap L$,
where $L$ ranges over the hyperplanes transverse
to $M$. Thus $M$ has only finitely many hyperplanes.

Since any two distinct vertices of $M$ are separated
by a hyperplane, $M$ has at most $2^k$ vertices,
where $k$ is the number of hyperplanes transverse
to $M$. Hence $M$ is a finite cube complex and,
in particular, is compact.

For (5), the cubes of $M$ are in one-to-one
correspondence with the cubes of $Y$ meeting $M$.
Thus only finitely many cubes of $Y$ meet $M$.
By (3), every positive-dimensional cube of $Y$
is a translate of a cube meeting $M$, since every
such cube meets a hyperplane. Hence the action of
$G$ on $Y$ is cocompact.

Finally, for (6), choose a hyperplane $gJ$ of $X$
such that $\rho(gJ)$ is the restricted wall
corresponding to $M$. Thus $G_M=G_{\rho(gJ)}$.
By Lemma~\ref{few}(2), $G_{gJ}$ has finite index
in $G_M$. Hence
\[
 G_M\sim G_{gJ}=gG_Jg^{-1}\sim gPg^{-1},
\]
where the last commensurability follows from
Theorem~\ref{dual}(4).
\end{proof}

\subsection{Nested cuts}

Let $\Gamma$ be a connected graph. For a subset
$C\subseteq V\Gamma$, put $C^*=V\Gamma\smallsetminus C$
and denote by $\bd C$ the set of edges of $\Gamma$
with one endpoint in $C$ and the other in $C^*$.

A \emph{cut} of $\Gamma$ is a partition $\{C,C^*\}$
of $V\Gamma$ into two nonempty subsets, called the
\emph{sides} of the cut.  Its
\emph{boundary} is $\bd C=\bd C^*$ and its
\emph{boundary size} is $|\bd C|$. A cut is said
to be \emph{tight} if both sides induce connected
subgraphs.

Two cuts $\{C,C^*\}$ and $\{D,D^*\}$ are
\emph{nested} if at least one of the four corners
\[
 C\cap D,\qquad C\cap D^*,\qquad
 C^*\cap D,\qquad C^*\cap D^*
\]
is empty. Equivalently, the corresponding walls
do not cross. A family of cuts is \emph{nested}
if its members are pairwise nested.

We shall use the following form of the nested cuts
theorem of Dicks and Dunwoody
\cite[Theorem~2.20 and Remark~2.21(ii)]{DD},
as stated in \cite[Theorem~2.1]{hamann}.

\begin{theorem}[Dicks--Dunwoody]\label{nestedcuts}
Let $\Gamma$ be a connected graph and let $n\geq 1$.
There exists an automorphism-invariant nested family
of tight cuts of boundary size at most $n$ such that
every nonempty proper subset of $V\Gamma$ with at
most $n$ boundary edges is a finite symmetric
difference of sides of these cuts.
\end{theorem}

\begin{remark}\label{tightcuts}
Let $\Gamma$ be a connected graph and let $n\geq 1$.
Each edge of $\Gamma$ lies in the boundaries of only
finitely many tight cuts of boundary size at most $n$
\cite[Proposition~4.1]{TW}. Consequently, only finitely
many such cuts separate any two vertices of $\Gamma$,
since each separating cut has a boundary edge on a
fixed finite path joining the two vertices.

Neither this observation nor Theorem~\ref{nestedcuts}
requires local finiteness.
\end{remark}

\begin{proof}[Proof of Theorem~\ref{main}]
Fix a halfspace $D$ of $Y$ and a vertex orbit $O$,
which is unbounded by Proposition~\ref{graph}(1).
We first show that both $D\cap O$ and $D^*\cap O$
are unbounded.

Suppose that $D\cap O$ is bounded. Fix $x\in O$.
Since $O$ is unbounded, we can choose $y\in O$ such
that
\[
 d_Y(x,y)>\operatorname{diam}(D\cap O),
\]
taking the diameter of the empty set to be zero.
Since $G$ acts by isometries and $O$ is $G$-invariant,
no translate of $D$ contains both $x$ and $y$.

Thus every translate of $D$ containing $x$ is bounded
by a hyperplane separating $x$ and $y$. Since there
are only finitely many such hyperplanes, there are
only finitely many distinct translates of $D$
containing $x$. Denote their number by $b$.

By transitivity on $O$, exactly $b$ translates of
$D$ contain each vertex of $O$.  Moreover, by
Proposition~\ref{graph}(3), every hyperplane of $Y$
bounds a translate of $D$. Thus at most $2b$
hyperplanes separate any two vertices of $O$,
contradicting the unboundedness of $O$.
 The same argument shows
that $D^*\cap O$ is unbounded.

By Proposition~\ref{graph}(4), the hyperplane
bounding $D$ is compact. Since $\bd D$ consists
precisely of the edges dual to this hyperplane,
$n=|\bd D|$ is finite.
Applying Theorem~\ref{nestedcuts} to $Y^{(1)}$
with this $n$, we obtain a $G$-invariant nested
family $\mathcal C$ of tight cuts of boundary size
at most $n$ such that $D$ is a finite symmetric
difference of sides of cuts in $\mathcal C$.

We claim that one of the cuts $\{C,C^*\}$ occurring
in this expression has both $C\cap O$ and $C^*\cap O$
unbounded. Otherwise, at least one side of each of
these cuts has bounded intersection with $O$.
Since a finite union of bounded sets is bounded,
there exists a bounded set $Z\subseteq O$ such that
the indicator function of each side occurring in
the expression for $D$ is constant on $O\smallsetminus Z$.
By \eqref{eq:indicator-identities}, the same holds
for $\ind_D$. Thus either $D\cap O$ or $D^*\cap O$
is bounded, a contradiction.

Consider the family of walls on $Y^{(0)}$ given by
\[
 \bigl\{\{gC,gC^*\}:g\in G\bigr\}.
\]
Since $\mathcal C$ is $G$-invariant and nested,
these walls are nested. Moreover, each is a tight
cut of boundary size at most $n$. Thus, by
Remark~\ref{tightcuts}, only finitely many of them
separate any two vertices of $Y$.

Apply the dual cube complex construction of
Section~\ref{sec:dual} to these walls.
Since no two walls cross, no two hyperplanes
of the resulting cube complex are transverse.
Thus it is a tree $T$. The principal orientations
give a $G$-equivariant map
\[
 \nu\colon Y^{(0)}\longrightarrow T^{(0)}.
\]
Explicitly, $\nu(y)$ chooses
the side of each wall containing $y$. Unlike
$\iota$, the map $\nu$ need not be injective.
Each wall corresponds to a single edge of $T$.
In particular, $G$ acts transitively on the
unoriented edges of $T$.

Let $f$ be the edge corresponding to $\{C,C^*\}$.
The two sides of $f$ pull back under $\nu$ to
$C$ and $C^*$.
Choose $e\in\bd C$. The stabiliser $G_f$ permutes
the finite set $\bd C$, while $G_e$ permutes the
finitely many walls whose boundaries contain $e$.
Thus $G_f\sim G_e$.

Let $M$ be the hyperplane of $Y$ dual to $e$.
Since $M$ has only finitely many dual edges,
$G_e$ has finite index in $G_M$. By
Proposition~\ref{graph}(6),
\[
 G_f\sim G_e\sim G_M\sim gPg^{-1}
 \qquad\text{for some }g\in G.
\]

We now show that $G$ has no global fixed point in $T$.
Suppose otherwise and let $z$ be a point fixed by $G$.
We may assume that $z$ is a vertex or an edge midpoint.
Choose the side of $f$ away from $z$, taking either
side if $z$ is its midpoint. Interchanging $C$ and
$C^*$ if necessary, we may assume that the chosen
side pulls back under $\nu$ to $C$.

Fix $a\in O$, so that $O=Ga$. Since $T$ is a
simplicial tree, the geodesic segment $[z,\nu(a)]$
meets the interiors of only finitely many edges.
By transitivity on edges, we may write these as
\[
 t_1^{-1}f,\ldots,t_m^{-1}f
\]
for some $t_1,\ldots,t_m\in G$.
Now let $t\in G$ be such that $ta\in C$.
Then $\nu(ta)$ lies on the chosen side of $f$,
so the segment $[z,\nu(ta)]$ meets the interior
of $f$. Since $z$ is fixed by $G$ and $\nu$ is
$G$-equivariant, we have
\[
 t^{-1}[z,\nu(ta)]=[z,\nu(a)].
\]
Thus $[z,\nu(a)]$ meets the interior of $t^{-1}f$.
It follows that $t^{-1}f=t_i^{-1}f$ for some $i$.
Hence $tt_i^{-1}\in G_f$, so $t\in G_ft_i$.
Consequently,
\[
 C\cap O\subseteq \bigcup_{i=1}^m G_ft_i a.
\]
Since $G_f$ permutes the finite set of endpoints
of the edges in $\bd C$ and acts by isometries,
all its orbits in $Y$ are bounded. Hence $C\cap O$
is bounded, contrary to our choice of $C$.

If there are inversions, subdivide every edge once.
Since $G$ acts transitively on the unoriented edges
of $T$, every edge admits an inversion interchanging
its two halves. Thus there is still a single edge
orbit and each new edge stabiliser has index two
in the stabiliser of the original edge.

We now have an action without inversions and
without a global fixed point. By
Proposition~\ref{graph}(2), $H$ has a finite orbit
in $Y^{(0)}$. Equivariance of $\nu$ gives a finite
$H$-orbit in $T$. Hence $H$ fixes a vertex of $T$.
Bass--Serre theory \cite{serre} now gives a
nontrivial splitting over a subgroup commensurable
with $gPg^{-1}$.

It remains to identify the commensurability class
of $P$. Choose $s\in S$ with $\D_sB\ne\varnothing$,
which exists since $\varnothing\ne B\ne G$.
Let $xK_\alpha$ be a coset with $\alpha$ maximal
among the classes occurring in the decomposition
of $\D_sB$. As $\D_sB$ is left $P$-invariant and
$P$-finite, Lemma~\ref{uniqueness}(2) gives
\[
 P\sim xK_\alpha x^{-1}.
\]
Since $K_\alpha\in\mathscr K$,
Lemma~\ref{cosetalgebra} implies that $P$ is
commensurable with a finite intersection of
conjugates of $H$, as required.
\end{proof}

\begin{corollary}\label{ordinary}
Conjectures \ref{kropholler} and \ref{kr} hold. In both cases the splitting can be chosen so that $H$ fixes a vertex of the Bass--Serre tree.
\end{corollary}
\begin{proof}
Theorem \ref{main} gives the assertion for Conjecture \ref{kr}. Under the hypotheses of Conjecture \ref{kropholler}, the Dunwoody--Roller reduction \cite{DR} (see also \cite[Lemma 2.6]{petrosyan}) gives a subgroup $L\leq H$ and an $L$-proper $L$-almost invariant set $A_0$ satisfying $LA_0H=A_0$. In particular, $LA_0L=A_0$.

Apply the construction to $(L,A_0)$. Every Boolean combination
of left translates of $A_0$ is still right $H$-invariant. Thus
the minimal pair satisfies $P\leq L$ and $BH=B$, so the original
subgroup $H$ fixes $o$. We may therefore use the gate projection onto $\F_H(X)$  as in the final paragraph of the proof
of Proposition~\ref{avoid}. The resulting finite $H$-orbit gives an $H$-fixed vertex in
the tree as before. The edge stabiliser is commensurable with
a finite intersection of conjugates of $L$, which after conjugation
is contained in $L\leq H$.
\end{proof}

\end{document}